\documentclass[11pt,reqno]{amsart}
\usepackage[T1]{fontenc}
\usepackage{lmodern,amssymb}
\usepackage[expansion=false]{microtype}
\usepackage[a4paper,hmargin=29mm,vmargin=25.4mm]{geometry}
\usepackage[hidelinks]{hyperref}
\hypersetup{pdftitle={Geodesic circles and the curvature of the Weil-Petersson metric},
  pdfauthor={Kefeng Liu, Xiaolan Nie, and Liangdi Zhang}}
\AtBeginDocument{\setlength{\parskip}{2pt plus .5pt minus .3pt}}
\newtheorem{mainthm}{Theorem}

\newtheorem{lemma}{Lemma}[section]
\newtheorem*{disklemma}{Lemma}
\newtheorem{proposition}[lemma]{Proposition}
\newtheorem{corollary}[lemma]{Corollary}
\theoremstyle{remark}
\newtheorem{remark}[lemma]{Remark}
\numberwithin{equation}{section}
\newcommand{\avg}[1]{\left\langle #1\right\rangle_C}
\newcommand{\WP}{\mathrm{WP}}
\newcommand{\ddc}{dd^{c}}
\allowdisplaybreaks[1]
\title[Geodesic circles and Weil--Petersson curvature]{Geodesic circles and the curvature of the Weil--Petersson metric}
\author{Kefeng Liu}
\address{Mathematical Sciences Research Center, Chongqing University of Technology,
Chongqing 400054, China}
\email{kefengliu@cqut.edu.cn}
\author{Xiaolan Nie}
\address{Department of Mathematics, Zhejiang Normal University, Jinhua Zhejiang, 321004, China}
\email{nie@zjnu.edu.cn}
\author{Liangdi Zhang}
\address{Mathematical Sciences Research Center, Chongqing University of Technology,
Chongqing 400054, China}
\email{ldzhang91@163.com}
\date{}
\makeatletter
\@ifundefined{subjclassname@2020}{%
  \@namedef{subjclassname@2020}{\textup{2020} Mathematics Subject Classification}%
}{}
\makeatother
\begin{document}

\begin{abstract}
Let $\mu$ be a harmonic Beltrami differential of unit Weil--Petersson
norm on a hyperbolic surface of finite area $A$. The first two nonconstant coefficients of
a weighted geodesic circle average give $\operatorname{Var}(A|\mu|^2)>1/7$
with respect to normalized area. This sharpens the classical
Weil--Petersson holomorphic sectional curvature bound by a factor of
$64/63$. For generically immersive families of pointed curves we obtain
an intersection inequality for the first kappa class with a divisorial
ramification term. In particular, every Kodaira fibration satisfies
$c_1^2/c_2<3-1/64$.
\end{abstract}
\maketitle

\section{Introduction}

For a Kodaira fibration $Z\to B$, Liu~\cite{LiuModuli} proved
$c_1(Z)^2/c_2(Z)<3$. Catanese and Rollenske~\cite{CR} recorded
LeBrun's question whether these slopes are bounded away from three.
Lin~\cite[Theorem~1.1 and Remark~1.1]{Lin} obtained a uniform gap of
$10^{-12}$ by comparing the Teichm\"uller and Weil--Petersson norms.
We obtain a gap of $1/64$ from the variation of the pointwise norm of a
harmonic Beltrami differential along the fibre.

Let $C$ be a complete hyperbolic surface of genus $g$ with $n$ punctures,
of curvature $-1$ and area $A=2\pi m$, where $m=2g-2+n>0$.
We use the Petersson Hermitian form $h$ and the K\"ahler form
$\omega_{\WP}=i h_{\alpha\bar\beta}\,dt^\alpha\wedge d\bar t^\beta$.
Write $H_{\WP}(\mu)$ for the holomorphic sectional curvature in the
direction represented by $\mu$. When $\mu$ has unit Weil--Petersson
norm, $A|\mu|^2$ has mean one. In Liu's curvature
formula~\cite[Lemma~1.1]{Liu}, the mean contributes $-1/(\pi m)$,
and the variance controls the remaining term.

\begin{mainthm}\label{thm:curvature}
For every harmonic Beltrami differential $\mu$ on $C$ with
$\int_C|\mu|^2\,dA=1$,
\begin{equation}\label{eq:headline}
 \begin{aligned}
 \frac1A\int_C(A|\mu|^2-1)^2\,dA&>\frac17,\\[2pt]
 H_{\WP}(\mu)&<-\frac{64}{63\,\pi m}.
 \end{aligned}
\end{equation}
\end{mainthm}

For a Kodaira fibration $p\colon Z\to B$ with classifying map $\varphi$,
the Ahlfors--Schwarz lemma and \eqref{eq:headline} bound the
Weil--Petersson area of $\varphi$. This area determines $K_{Z/B}^2$
by Liu's formula~\cite[Lemma~1.2]{Liu}, giving the slope bound in
Corollary~\ref{cor:slope}. On a higher-dimensional base the
determinant of the pullback metric also records the divisors along
which $\varphi$ loses rank.

Let $\varphi:X\to\overline{\mathcal M}_{g,n}$ classify a stable family
over a smooth connected projective variety of dimension $d\ge1$.
Assume the family is smooth on $U=X\setminus D$, where $D$ is a reduced
simple normal crossings divisor, and put $\theta=\varphi^*\kappa_{1,n}$.

\begin{mainthm}\label{thm:families}
Suppose $\varphi$ is generically immersive. Let $R_\varphi$ be the
closure in $X$ of the divisorial zeros of $\bigwedge^d d\varphi$ on $U$.
Then
\begin{equation}\label{eq:intersection}
 0<\theta^d<
 \frac{63}{64}\,\frac{2m}{d+1}\,
 (K_X+D-R_\varphi)\cdot\theta^{d-1}.
\end{equation}
\end{mainthm}

Along a prime divisor meeting $U$, the coefficient of $R_\varphi$ is
the minimum vanishing order of the maximal minors of $d\varphi$ in local
charts of the moduli stack. Over a curve this is the ramification order
at an interior point. When the boundary consists of singular-fibre
values, Corollary~\ref{cor:curve} identifies $\deg(K_X+D-R_\varphi)$
with the total negative curvature divided by $2\pi$.

\section{Geodesic circles and the proof of Theorem A}\label{sec:curvature}

Let $C$ be a connected, complete, oriented hyperbolic orbifold of
curvature $-1$, without boundary and of finite area $A$.
Write $\avg{f}=A^{-1}\int_C f\,dA$ and
$L=-\Delta=-\operatorname{div}\nabla$.

Fix an integer $k\ge1$ and a nonzero square-integrable holomorphic
section $q$ of $K_C^k\otimes E$, with $E$ a flat unitary orbifold line
bundle. Normalize its squared hyperbolic norm by $s=|q|^2/\avg{|q|^2}$.
For the moments $m_j=\avg{sL^js}$ we have
$m_0=1+V$, where $V=\avg{(s-1)^2}$.

On compact hyperbolic orbifolds
with trivial twist, the identities \eqref{eq:moments} follow from
Kravchuk, Maz\'a\v c and Pal~\cite[\S2.7, (56)--(57)]{KMP} and already
imply the non-strict variance bound. Their $S_{2k}$ is the normalized
fourth moment $m_0$~\cite[\S4.7, (202)--(204)]{KMP}. The disk
calculation below also applies at cusps and
with unitary twists. The pointwise identities rule out equality.

Set $w=2k$. In a uniformizing disk centered at $x$, choose a parallel
unitary frame for $E$ and write $s_x$ for the lift of $s$. In the disk
metric $4|dz|^2/(1-|z|^2)^2$ we have
$s_x(z)=(1-|z|^2)^w|p(z)|^2$, where $p(z)=\sum_{j\ge0}a_jz^j$ is
holomorphic. Put $B_j(x)=|a_j|^2$. For $0\le t<1$, let $T_t s(x)$
denote the angular average of $s_x$ on $|z|=\sqrt t$, a hyperbolic
circle of radius $2\operatorname{arctanh}\sqrt t$. Parseval's identity gives
\begin{equation}\label{eq:circle}
 (1-t)^{-w}T_ts(x)=\sum_{j\ge0}B_j(x)t^j .
\end{equation}
The $B_j$ are independent of the frame and of rotations about $x$,
and $B_0=s$.

\begin{disklemma}[Circle coefficients and moments]
For the first two nonconstant coefficients of \eqref{eq:circle} and
the moments of $s$, one has
\begin{gather}
 \begin{aligned}
 B_1&=(w-L)s,\\
 4B_2&=\big[L^2-(4w+2)L+2w(w+1)\big]s,
 \end{aligned}\label{eq:jets}\\[4pt]
 \begin{aligned}
 |\nabla s|^2&=sB_1,\\
 |\nabla(B_1+ws)|^2&=4B_1B_2,
 \end{aligned}\label{eq:jetgrad}\\[4pt]
 \begin{aligned}
 m_1&=km_0,\\
 m_3&=(9k+1)m_2-12k^2m_1 .
 \end{aligned}\label{eq:moments}
\end{gather}
\end{disklemma}

\begin{proof}
The radial Laplacian is
$(1-t)^2\partial_t(t\partial_t)$. If $T_ts=c_0+c_1t+c_2t^2+\cdots$,
the first two iterates of the radial Laplacian at $t=0$ give $\Delta s=c_1$ and
$\Delta^2s=4c_2-2c_1$. Substituting the coefficients from
\eqref{eq:circle} gives \eqref{eq:jets}.

Moving the center to $u$ replaces $p(z)$ by
\[
 p_u(z)=(1-|u|^2)^k(1+\bar uz)^{-w}
              p\big((z+u)/(1+\bar uz)\big).
\]
Writing $a_j(u)=[z^j]p_u(z)$, differentiation at $u=0$ gives
$\partial_u a_j=(j+1)a_{j+1}$ and
$\partial_{\bar u}a_j=-(w+j-1)a_{j-1}$, with $a_{-1}=0$.
Thus $\partial_u s=a_1\bar a_0$ and
$\partial_u(B_1+ws)=2a_2\bar a_1$. At the disk center,
$|\nabla h|^2=|\partial_u h|^2$ for real $h$, proving \eqref{eq:jetgrad}.

At a cusp of width one write $q=f(z)(dz)^k$ in a parallel frame,
where $z=x+iy$. The unitary holonomy gives frequencies $j+\beta$,
$j\in\mathbb Z$, for some $0\le\beta<1$. Square integrability and
Parseval imply that each nonzero Fourier coefficient satisfies
\[
 \int_{y_0}^{\infty}y^{2k-2}e^{-4\pi(j+\beta)y}\,dy<\infty.
\]
Thus $j+\beta>0$. The series for $f$ and its derivatives therefore decay
exponentially as $y\to\infty$. Since $s$ is proportional to
$y^{2k}|f|^2$, all boundary terms in the following integrations by
parts vanish. At cone points Green's formula holds in the finite
uniformizing charts.

Integrating the first identity of \eqref{eq:jetgrad} gives
$m_1=wm_0-m_1$. Integrating the second identity and substituting
\eqref{eq:jets} gives
\[
 \avg{|\nabla((2w-L)s)|^2}
 =\avg{((w-L)s)\big([L^2-(4w+2)L+2w(w+1)]s\big)} .
\]
Moving $L$ between the factors and using $wm_0=2m_1$ gives
$2m_3-(9w+2)m_2+6w^2m_1=0$. This proves \eqref{eq:moments}.
\end{proof}

\begin{proposition}\label{prop:variance}
Let $\Lambda_k$ be the larger root of
$x^2-(9k+1)x+12k^2=0$. The normalized squared norm $s$ satisfies
\begin{equation}\label{eq:variance-bound}
 \avg{(s-1)^2}>\frac{k}{\Lambda_k-k}.
\end{equation}
\end{proposition}
\begin{proof}
Green's formula gives $m_2=\avg{\nabla s\cdot\nabla Ls}$ and
$m_3=\avg{|\nabla Ls|^2}$. Cauchy--Schwarz yields
$m_2^2\le m_1m_3$. Since $m_1=k(1+V)>0$, \eqref{eq:moments}
implies $\lambda^2-(9k+1)\lambda+12k^2\le0$ for $\lambda=m_2/m_1$.
Thus
\[
 \lambda\le\Lambda_k=\frac{9k+1+\sqrt{33k^2+18k+1}}{2}.
\]
A second Cauchy--Schwarz inequality gives
$m_1^2=\avg{(s-1)Ls}^2\le Vm_2$, hence $k(1+V)\le\Lambda_k V$.

If $V=k/(\Lambda_k-k)$, then $\lambda=\Lambda_k$ and equality holds
in $m_1^2\le Vm_2$. Thus $Ls=\Lambda_k(s-1)$. Set
$F(t)=t[\Lambda_k-(\Lambda_k-2k)t]$. By
\eqref{eq:jets} and \eqref{eq:jetgrad},
\begin{equation}\label{eq:gradient-equality}
 |\nabla s|^2=s(2ks-Ls)=F(s).
\end{equation}
The quadratic defining $\Lambda_k$ is negative at $6k$, so
$\Lambda_k>6k$. By cusp decay, $s$ attains a positive maximum $s_*$.
There $F(s_*)=0$, so
$s_*=\Lambda_k/(\Lambda_k-2k)$ and $F'(s_*)=-\Lambda_k$.
Taking the Hessian of \eqref{eq:gradient-equality} there gives
$2H^2=-\Lambda_k H$ for the Hessian endomorphism $H$ of $s$.
Its nonzero eigenvalues are $-\Lambda_k/2$. Since
$\operatorname{tr}H=-\Lambda_k(s_*-1)$, this forces
\[
 \operatorname{rank}H=\frac{4k}{\Lambda_k-2k}\in(0,1),
\]
a contradiction. At a cone point the calculation applies to the lifted maximum.
\end{proof}

\begin{proof}[Proof of Theorem~\ref{thm:curvature}]
In the metric $\rho|dz|^2$, write the quadratic differential associated
with $\mu$ as $q=\phi(z)(dz)^2$. It has at most simple poles at the
punctures, and the Beltrami coefficient is $\overline{\phi(z)}/\rho(z)$.
Since $\mu$ has unit Weil--Petersson norm, $s=A|\mu|^2$. Taking $k=2$
in \eqref{eq:variance-bound} gives $V>1/7$, since $\Lambda_2=16$.

Put $v=s-1$ and $G=(1+L/2)^{-1}$. This positive self-adjoint operator
fixes constants and preserves nonnegative functions by the heat formula
$G=\int_0^\infty e^{-t}e^{-tL/2}\,dt$.
Tromba~\cite{Tromba} and Wolpert~\cite{Wolpert} computed the curvature
tensor in the closed case. For punctured surfaces see
Wolpert~\cite[\S5, (5)--(6)]{W12}. In our normalization,
Liu~\cite[proof of Lemma~1.1]{Liu} gives the diagonal formula
\begin{equation}\label{eq:W}
 \begin{aligned}
 H_{\WP}(\mu)&=-2\int_C|\mu|^2G(|\mu|^2)\,dA\\
             &=-\frac2A\bigl(1+\avg{vGv}\bigr).
 \end{aligned}
\end{equation}
Here $\avg{v}=0$ and \eqref{eq:moments} gives $\avg{vLv}=2(1+V)$.
With $A=2\pi m$, \eqref{eq:W} gives the curvature bound once
$\avg{vGv}>1/63$. Cauchy--Schwarz and the monotonicity of
$t^2/(1+2t)$ for $t>0$ give
\[
 \avg{vGv}\ge\frac{V^2}{\avg{vG^{-1}v}}
       =\frac{V^2}{1+2V}>\frac1{63}.\qedhere
\]
\end{proof}

\begin{corollary}\label{cor:cone}
For hyperbolic orbifolds of genus $g$ with $n$ cusps and fixed cone
orders $e_1,\ldots,e_r$, put
$m_{\rm orb}=2g-2+n+\sum_{j=1}^r(1-e_j^{-1})$.
Let $h$ be the Petersson metric on Teichm\"uller space defined by
orbifold integration. Its holomorphic sectional curvature satisfies
\[
 H_{\WP}<-\frac{64}{63\pi m_{\rm orb}}.
\]
\end{corollary}
\begin{proof}
By Selberg's lemma the uniformizing group has a torsion-free subgroup
of finite index $N$. The corresponding topological cover induces a
holomorphic map of Teichm\"uller spaces by lifting Beltrami differentials.
Harmonic representatives lift through the local hyperbolic isometries,
so the induced Petersson metric is $Nh$. The covering surface has area
$2\pi N m_{\rm orb}$. The Gauss equation and Theorem~\ref{thm:curvature}
give $H_{Nh}<-64/(63\pi N m_{\rm orb})$, and $H_h=N H_{Nh}$.
\end{proof}

\section{Divisorial ramification and the proof of Theorem B}\label{sec:ramification}

Let $U_0=\{x\in U:\operatorname{rank}d\varphi_x=d\}$.
On $U$ write $\eta=\varphi^*\omega_{\WP}$ and
$\Omega=\eta/(2\pi^2)$. For the universal stable curve $\pi$ with
marked divisor $P$, put $\mathcal L=\omega_\pi(P)$. The Deligne
pairing $\langle\mathcal L,\mathcal L\rangle$ has first Chern class
$\kappa_{1,n}=\pi_*(c_1(\mathcal L)^2)$. The Chern form of the
metrized pairing pulls back to $\Omega$ on $U$ by
Wolpert~\cite[Corollary~5.11]{Wolpert} and Takhtajan and
Zograf~\cite[p.~424, after (5.3)]{TZ}. This metric
extends continuously by Freixas i Montplet~\cite[Corollary~4.8 and
(6.23)]{Freixas}. Its pulled-back weights extend $\Omega$ to a
positive current in $\theta$ with continuous potentials on $X$.
By Bedford and Taylor~\cite{BT},
\begin{equation}\label{eq:kappa-volume}
 \theta^d=\int_X\Omega^d=\int_{U_0}\Omega^d>0,
\end{equation}
since $\Omega^d$ gives no mass to proper analytic subsets and is a
volume form on $U_0$.

\begin{lemma}\label{lem:log-ricci}
The form $-\operatorname{Ric}(\eta)/(2\pi)$ on $U_0$ extends to a
closed positive current $T$ in $c_1(K_X+D-R_\varphi)$.
\end{lemma}
\begin{proof}
For a local frame $e$ of $\det T_X(-\log D)$ set
$b_e=\log\|(\bigwedge^d d\varphi)e\|_{\WP}^2$.
Wolpert's bisectional curvature formula~\cite[\S5, (6)]{W12} and the
Gauss equation give $\ddc b_e=-\operatorname{Ric}(\eta)/(2\pi)\ge0$
on $U_0$, where $\ddc=(i/2\pi)\partial\bar\partial$.

For $D=(z_1\cdots z_\ell=0)$ take $e=(z_1\cdots z_\ell)
\partial_1\wedge\cdots\wedge\partial_d$. Hadamard's inequality and the
Ahlfors--Schwarz lemma~\cite{Ahlfors} on coordinate disks, with
the curvature bound \eqref{eq:headline}, give locally
\begin{align*}
 e^{b_e}&\le
 \prod_{j\le\ell}\|d\varphi(z_j\partial_j)\|^2
 \prod_{j>\ell}\|d\varphi(\partial_j)\|^2\\
 &\le C\prod_{j\le\ell}\bigl(\log(1/|z_j|)\bigr)^{-2}.
\end{align*}
Thus $b_e$ extends plurisubharmonically across $D$ and the rank-drop
locus, and the currents $\ddc b_e$ glue to $T_0\in c_1(K_X+D)$.

At a general point of a component $(z_1=0)$ of $R_\varphi$ of
multiplicity $r$, write $(\bigwedge^d d\varphi)e=z_1^r\xi$ with
$\xi$ nonvanishing. Then $b_e=r\log|z_1|^2+\log\|\xi\|^2$.
Siu's decomposition~\cite{Siu} gives $T=T_0-[R_\varphi]\ge0$.
\end{proof}

\begin{proposition}\label{prop:ricci-trace}
On $U_0$ one has
\begin{equation}\label{eq:ricci-trace}
 T\wedge\Omega^{d-1}>\frac{32(d+1)}{63m}\,\Omega^d.
\end{equation}
\end{proposition}
\begin{proof}
By Theorem~\ref{thm:curvature} and the Gauss equation,
$H_\eta<-64/(63\pi m)$. In an $\eta$-unitary frame, averaging over the
unit sphere with probability measure $d\nu$ gives
\begin{align*}
 \frac{T\wedge\Omega^{d-1}}{\Omega^d}
 &=-\frac{\pi}{d}\sum_{i,j}R^\eta_{i\bar i j\bar j}\\
 &=-\frac{\pi(d+1)}2\int_{|v|=1} H_\eta(v)\,d\nu(v)\\
 &>\frac{32(d+1)}{63m}.\qedhere
\end{align*}
\end{proof}

\begin{proof}[Proof of Theorem~\ref{thm:families}]
Write $\Omega=\omega_0+\ddc u$ with $\omega_0\in\theta$ smooth and $u$ continuous.
For a closed positive current $Q$, the identity
$\Omega\wedge Q=\omega_0\wedge Q+\ddc(uQ)$~\cite{BT} computes the
intersection by Stokes' theorem. Applying Lemma~\ref{lem:log-ricci},
the trace estimate \eqref{eq:ricci-trace}, and the volume identity
\eqref{eq:kappa-volume} gives
\begin{align*}
 (K_X+D-R_\varphi)\cdot\theta^{d-1}
 &=\int_X T\wedge\Omega^{d-1}\ge\int_{U_0}T\wedge\Omega^{d-1}\\
 &>\frac{32(d+1)}{63m}\int_{U_0}\Omega^d
   =\frac{32(d+1)}{63m}\,\theta^d .\qedhere
\end{align*}
\end{proof}

\subsection*{Families over curves}
Let $B$ be a smooth connected projective curve, $S\subset B$ a
finite set, $U=B\setminus S$ and $d_S=2g(B)-2+|S|$.

\begin{proposition}\label{prop:schwarz}
Let $(N,\omega_N)$ be a K\"ahler manifold and
$F\colon\widetilde U\to N$ a nonconstant holomorphic map from the
universal cover, equivariant for an isometric action of $\pi_1(U)$ on $N$.
Let $\eta$ denote the form on $U$ induced by $F^*\omega_N$.
Suppose the holomorphic sectional curvature of $N$ along $dF$ is at
most $-a<0$ wherever $dF\ne0$. Then $d_S>0$ and
$a\eta\le\omega_{\rm P}$, where $\omega_{\rm P}$ is the complete
hyperbolic area form on $U$. The zero divisor of $dF$ descends to a
divisor $R_F$ of finite degree on $U$. For some $\alpha_p\ge0$,
$p\in S$, one has
\begin{equation}\label{eq:mass}
 d_S-\deg R_F-\frac a{2\pi}\int_U\eta
 =\sum_{p\in S}\alpha_p+
  \frac1{2\pi}\int_{U\setminus\operatorname{supp}R_F}(-K_\eta-a)\eta ,
\end{equation}
where $K_\eta$ is the Gaussian curvature on the immersive locus.
\end{proposition}
\begin{proof}
The Gauss equation gives $K_\eta\le-a$ off the zeros. Ahlfors'
lemma~\cite{Ahlfors} on expanding disks excludes $\mathbb C$ and
$\mathbb P^1$ as universal covers, and on the unit disk it gives
$a\eta\le\omega_{\rm P}$. For a local frame $e$ of $T_B(-S)$ the
weight $\log\|e\|_\eta^2$ is subharmonic, with curvature
$(-K_\eta)\eta/(2\pi)$ off the zeros of $dF$ and an atom of mass $k$
at each zero of order $k$, since locally $dF(\partial_z)=z^k\xi$
with $\xi(0)\ne0$. At $p\in S$ cusp comparison gives
$\|z\partial_z\|_\eta^2=O((\log(1/|z|))^{-2})$, so the weight
extends subharmonically. Its curvature measure has total mass
$-\deg T_B(-S)=d_S$. Removing the interior atoms and the boundary
atoms $\alpha_p$ gives \eqref{eq:mass}.
\end{proof}

Now let $\varphi\colon B\to\overline{\mathcal M}_{g,n}$ classify a
stable family with smooth general fibre and nonconstant moduli.
Take $S$ to be its singular-fibre values. On $U=B\setminus S$,
let $R_\varphi$ be the zero divisor of $d\varphi$
and write $\eta=\varphi^*\omega_{\WP}$ and
$U^*=U\setminus\operatorname{supp}R_\varphi$.

\begin{corollary}\label{cor:curve}
The complete hyperbolic area form $\omega_{\rm P}$ on $U$ satisfies
\begin{equation}\label{eq:pointwise}
 \eta<\frac{63}{64}\,\pi m\,\omega_{\rm P}.
\end{equation}
Moreover,
\begin{align}
 0<\deg_B\varphi^*\kappa_{1,n}
   &<\frac{63}{64}\,m(d_S-\deg R_\varphi),\label{eq:family-gap}\\
 2\pi(d_S-\deg R_\varphi)&=\int_{U^*}(-K_\eta)\,\eta.
 \label{eq:nodal-mass}
\end{align}
\end{corollary}
\begin{proof}
Taking $d=1$ in \eqref{eq:intersection} gives \eqref{eq:family-gap}.
Apply Proposition~\ref{prop:schwarz} to the equivariant lift of
$\varphi$ into Teichm\"uller space with $a=64/(63\pi m)$. By
Theorem~\ref{thm:curvature} and the Gauss equation, $K_\eta<-a$
on $U^*$. At a point of equality in $a\eta\le\omega_{\rm P}$,
$\log(a\eta/\omega_{\rm P})$ would attain a maximum, although its
$\ddc$ there equals $(-K_\eta\eta-\omega_{\rm P})/(2\pi)>0$.
This proves \eqref{eq:pointwise}.

To compute the boundary mass $\alpha_p$ at $p\in S$, take a base
coordinate $z$ centered at $p$ and deformation coordinates
$(t_1,\ldots,t_b,v_1,\ldots,v_r)$ at $\varphi(p)$, where the $t_j$
smooth the nodes. Melrose and Zhu~\cite[Theorem~2, (8)--(9)]{MZ}
give the local metric comparison
\[
 ds^2_{\WP}\asymp
  \sum_{j=1}^b\frac{|dt_j|^2}{|t_j|^2(\log(1/|t_j|))^3}
       +\sum_{\ell=1}^r|dv_\ell|^2 .
\]
Along the base, $t_j=z^{e_j}u_j(z)$ with $e_j\ge1$ and
$u_j(0)\ne0$. Hence $zt'_j/t_j\to e_j$, while $zv'_\ell=O(|z|)$.
Since $b\ge1$, pulling back the metric estimate gives
\[
 \log\|z\partial_z\|_\eta^2=-3\log\log(1/|z|)+O(1).
\]
This weight has Lelong number zero. Thus $\alpha_p=0$ for all $p\in S$, and \eqref{eq:mass}
gives \eqref{eq:nodal-mass}. If a smooth-fibre value $p$ is also
deleted, the log tangent weight there has an atom of mass
$1+\operatorname{ord}_p d\varphi$.
\end{proof}

The correction in \eqref{eq:family-gap} is compatible with finite
base change. For a finite map $j\colon B'\to B$ of degree $N$, put
$S'=(j^{-1}S)_{\rm red}$ and let $R_j^\circ$ denote the ramification
divisor of $j$ on $B'\setminus S'$. Logarithmic Riemann--Hurwitz gives
$d_{S'}=Nd_S+\deg R_j^\circ$, and the chain rule gives
$R_{\varphi\circ j}=j^*R_\varphi+R_j^\circ$.
Thus both sides of the degree bound scale by $N$.

\subsection*{Chern numbers of the total space}

Let $p\colon Z\to B$ be a regular semistable pointed model with
nonconstant moduli. Write $\tau\colon Z\to Z_{\rm st}$ for its
stabilization and $\varphi$ for the classifying map of the stabilized
family. Here $S$ denotes the singular-fibre values of $p$, and
$R_\varphi$ is computed on $B\setminus S$. Let $P=\sum_iP_i$ be the
divisor of disjoint marked sections through the smooth locus, let
$P_{\rm st}=\tau_*P$, and set $D_Z=P+(p^{-1}S)_{\rm red}$. With
compatible canonical divisors put
\[
 E=K_{Z/B}+P-\tau^*(K_{Z_{\rm st}/B}+P_{\rm st}).
\]
\begin{corollary}\label{cor:slope}
Let $e$ denote the topological Euler characteristic. Then $E^2\le0$ and
\begin{equation}\label{eq:log-slope}
 \frac{(K_Z+D_Z)^2}{e(Z\setminus D_Z)}
 <3-\frac1{64}-\frac{63}{64}\frac{\deg R_\varphi}{d_S}
       +\frac{E^2}{m d_S}.
\end{equation}
In particular, a Kodaira fibration $p\colon Z\to B$ satisfies
\begin{equation}\label{eq:kodaira-slope}
 \frac{c_1(Z)^2}{c_2(Z)}<3-\frac1{64}.
\end{equation}
\end{corollary}
\begin{proof}
The stable model has local equation $xy=z^k$ at a node, so its
relative log dualizing class is Cartier. The exceptional divisor $E$
is orthogonal to pullbacks. The intersection matrix of the contracted
curves is negative definite. Thus $E^2\le0$, with equality exactly
when $E=0$, and the projection formula gives
\begin{equation}\label{eq:relative-square}
 (K_{Z/B}+P)^2=\deg_B\varphi^*\kappa_{1,n}+E^2.
\end{equation}
Since the fibres are reduced,
$K_Z+D_Z=K_{Z/B}+P+p^*(K_B+S)$. The class $K_{Z/B}+P$ has fibre
degree $m$, and the punctured fibre over $B\setminus S$ has Euler
characteristic $-m$. By \eqref{eq:relative-square} and multiplicativity
of the Euler characteristic, we obtain
\begin{align*}
 (K_Z+D_Z)^2&=\deg_B\varphi^*\kappa_{1,n}+E^2+2md_S,\\
 e(Z\setminus D_Z)&=md_S .
\end{align*}
Taking the ratio and applying \eqref{eq:intersection} with $d=1$ and
$D=S$ gives the log slope bound. For a Kodaira fibration, $P=E=0$,
$S=\varnothing$, and $e(Z)=c_2(Z)$. Dropping the nonpositive
ramification term gives the stated bound for $c_1(Z)^2/c_2(Z)$.
\end{proof}

\begin{remark}\label{rem:sharper-slope}
Using the Schwarz lemma for the lifted classifying map and a sharper
comparison of the Weil--Petersson and Teichm\"uller norms, we can
improve~\eqref{eq:kodaira-slope}~to
\[
 \frac{c_1(Z)^2}{c_2(Z)}<3-\frac{5}{89}.
\]
\end{remark}

For each marked section put $L_i=P_i^*\omega_{Z/B}$. By adjunction,
$K_{Z/B}\cdot P_i=\deg_B L_i=-P_i^2$. Expanding the left-hand side
of \eqref{eq:relative-square} and applying \eqref{eq:intersection}
with $d=1$ and $D=S$ gives
\[
 K_{Z/B}^2+\sum_i\deg_B L_i
   <\frac{63}{64}\,m(d_S-\deg R_\varphi)+E^2.
\]

\section*{Funding}
Kefeng Liu is partially supported by the National Key Research and
Development Program of China (grant~2024YFA1013201), the Natural Science
Foundation of Chongqing (grant~CSTB2024NSCQ-LZX0040), and the Special
Project of Chongqing Municipal Science and Technology Bureau
(grant~2025CCZ015).

Liangdi Zhang is supported by the National Natural Science Foundation
of China (grant~12601080), the General Program of the Natural Science
Foundation of Chongqing (grant~CSTB2026NSCQ-GPX1340), the Scientific
Research Foundation of Chongqing University of Technology
(grant~2026ZDZ012), the Youth Project of the Science and Technology
Research Program of Chongqing Education Commission of China
(grant~KJQN202601108), and the Chongqing Natural Science Foundation
Innovation and Development Joint Fund (grant~CSTB2025NSCQ-LZX0059).

\section*{Declaration of AI use}
The authors used ChatGPT for preliminary proof development, numerical
experiments, and proofreading, and OpenAI Codex to revise the exposition,
cross-references, and typesetting. The authors take full responsibility
for the content of this article.

\end{document}